\documentclass[11pt]{amsart}
\usepackage[left=3cm,right=3cm,top=3cm,bottom=3cm]{geometry}
\usepackage{mathrsfs,amssymb}
\usepackage{amsmath,latexsym}
\usepackage[varg]{pxfonts}
\usepackage{enumitem,array,booktabs,placeins}
\usepackage[numbers,sort&compress]{natbib}
\usepackage[hidelinks]{hyperref}
\usepackage{xcolor}
\newtheorem{theorem}{Theorem}[section]
\newtheorem{proposition}[theorem]{Proposition}
\newtheorem{lemma}[theorem]{Lemma}
\newtheorem{corollary}[theorem]{Corollary}
\newtheorem{example}[theorem]{Example}
\theoremstyle{remark}
\newtheorem{remark}[theorem]{Remark}
\theoremstyle{plain}
\numberwithin{equation}{section}
\allowdisplaybreaks[4]
\def\A{\mathscr{A}}
\def\B{\mathscr{B}}
\def\H{\mathscr{H}}

\def\U{\mathscr{U}}

\def\R{\mathscr{M}}

\def\J{\mathcal{J}}

\makeatletter
\@namedef{subjclassname@2020}{\textup{2020} Mathematics Subject Classification}
\makeatother

\hypersetup{
  pdftitle={Pinching and unitary orbits in properly infinite factors},
  pdfauthor={Zhenquan Wang and Liguang Wang}
}

\begin{document}

\title[Pinching and unitary orbits in properly infinite factors]{Pinching and unitary orbits in properly infinite factors}

\author[Z. Wang]{Zhenquan Wang}
\address[Z. Wang]{School of Mathematical Sciences, Qufu Normal University, Qufu, Shandong, 273165, China}
\email{wangzhenquan1997@163.com}

\author[L. Wang]{Liguang Wang}
\address[L. Wang]{School of Mathematical Sciences, Qufu Normal University, Qufu, Shandong, 273165, China}
\email{wangliguang0510@163.com}

\thanks{ORCID iDs:  \href{https://orcid.org/0009-0009-0976-8466}{https://orcid.org/0009-0009-0976-8466} (Zhenquan Wang),  \href{https://orcid.org/0000-0001-6449-7405}{https://orcid.org/0000-0001-6449-7405} (Liguang Wang)}

\begin{abstract}


Conditions for an operator $A$ in  {a factor of type $\mathrm{II}_\infty$ or  type $\mathrm{III}$} to have a pinching are given. These results yield weak operator approximation by unitary conjugates and strong$^*$ operator approximation by averages of two conjugates. 
For $A$ in a properly infinite factor ${\R}$, the  {Dixmier} set $D_{{\R}}(A)$ contains the closed unit ball if and only if the essential numerical range of $A$ contains the closed unit ball  $\overline{\mathbb D}$  {of the complex plane}. 
\end{abstract}
\maketitle

\section{Introduction}

Let ${\H}$ be a separable infinite-dimensional complex Hilbert space and ${\B}({\H})$ the algebra of all bounded linear operators on ${\H}$. For $T\in {\B}({\H})$, let $T^*$ denote the adjoint of $T$. A linear operator $Q$ is an idempotent on ${\H}$ if $Q^2=Q$. A projection $P$ on ${\H}$ is an idempotent satisfying  $P=P^* $.

Let ${\R}\subseteq{\B}({\H})$ be a unital von Neumann algebra. We write $p\sim q$ for Murray--von Neumann equivalence if there exists a partial isometry $v\in{\R}$ such that $v^*v=p$ and $vv^*=q$.  Throughout this paper we always assume that ${\R}$ is a properly infinite factor. Hence its identity $I$ contains two orthogonal subprojections each equivalent to $I$. A projection $p$ is finite if $q\le p$ and $q\sim p$ imply $q=p$. Since ${\R}$ acts on a separable Hilbert space, every infinite projection in ${\R}$ is equivalent to $I$. In type $\mathrm{III}$ factors,  every nonzero projection is infinite \cite[Sections~6.1--6.3]{KR1986}. When ${\R}$ is a type $\mathrm I_\infty$ factor, we always assume ${\R}={\B}({\H})$ with ${\H}$ an infinite dimensional Hilbert space.

We use $\mathrm{WOT}$, $\mathrm{SOT}$ and $\mathrm{SOT}^*$ to denote 
the weak operator topology,  {the} strong operator topology and  {the} strong$^*$ operator topology, respectively. 
Let $A\in{\R}$. We say $(X_n)$ is an operator diagonal of $A$ in ${\R}$ if there exist isometries $V_n\in{\R}$ such that with $p_n=V_nV_n^*$, we have
$$
 V_n^*V_n=I,\qquad p_np_m=0\ (n\ne m),\qquad
 \sum_np_n=I\ \text{in }\mathrm{SOT},\qquad X_n=V_n^*AV_n .
$$
The map $U:{\H}\to\bigoplus_n{\H}$ defined by $U\xi=(V_n^*\xi)_n$ ($\xi\in {\H}$) is a unitary. The sum $\sum_n p_nAp_n$  converges in $\mathrm{SOT}$ since $\sum_n\|p_nAp_n\xi\|^2\le\|A\|^2\|\xi\|^2$. The sum $\sum_n p_nAp_n$ is said to be a pinching of $A$ and it satisfies
$$
 U\left(\sum_n p_nAp_n\right)U^*=\bigoplus_n X_n .
$$

Let ${\J}$ be the norm-closed ideal of ${\R}$ generated by its finite projections, and let $\pi:{\R}\to{\R}/{\J}$ be the quotient map. When ${\R}={\B}({\H})$ is a  type $\mathrm I_\infty$ factor, ${\J}=\mathcal K({\H})$, the ideal of compact operators on $\H$. When ${\R}$ is a type $\mathrm{III}$ factor, ${\J}=\{0\}$. When ${\R}$ is a type $\mathrm{II}_\infty$ factor, we fix a faithful normal semifinite trace $\tau$ of $\R$ and write
$$
 \mathcal T_\tau=\{T\in{\R}:\tau(|T|)<\infty\},\qquad
 \mathcal K_\tau=\overline{\mathcal T_\tau}^{\|\cdot\|} {,}
$$
where $|T|=(T^*T)^{1/2}.$ We claim that for  {a} type $\mathrm{II}_\infty$ factor ${\R}$, ${\J}=\mathcal K_\tau$. Indeed, a projection in ${\R}$ is finite exactly when its trace is finite. The two-sided ideal $\mathcal T_\tau$ therefore contains the finite projections, giving ${\J}\subseteq\mathcal K_\tau$. For $T\in\mathcal T_\tau$, let $p_\epsilon=1_{[\epsilon,\infty)}(|T|)$ be the spectral projection of $|T|$ for $[\epsilon,\infty)$. Then
$$
 \tau(p_\epsilon)\le\epsilon^{-1}\tau(|T|),\qquad
 Tp_\epsilon\in{\J},\qquad \|T-Tp_\epsilon\|\le\epsilon.
$$
Thus $\mathcal T_\tau\subseteq{\J}$. If $\|T-I\|<1$, then $|T|\ge(1-\|T-I\|)I$ and $\tau(|T|)=\infty$. Hence $I\notin\mathcal K_\tau$.

Write $\mathbb D=\{z\in\mathbb C:|z|<1\}$ and $W(A)=\{\langle A\xi,\xi\rangle:\|\xi\|=1\}$ for $A\in{\B}({\H})$. If $a$ belongs to a unital $C^*$-algebra $\mathcal A$, then its algebraic numerical range is
$$
W_{\mathcal A}(a)=\{\omega(a):\omega\in S(\mathcal A)\}
$$
where
$$
  S(\mathcal A)=\{\omega\in\mathcal A^*:\omega\ge0,\ \omega(1)=1\}.
$$
We use $\sigma(a)$ for the spectrum and $\operatorname{Re}a=(a+a^*)/2$, $\operatorname{Im}a=(a-a^*)/(2i)$. The compact convex set $W_{\mathcal A}(a)$ has support function
$$
 h_{W_{\mathcal A}(a)}(\theta)
 :=\sup_{z\in W_{\mathcal A}(a)}\operatorname{Re}(e^{-i\theta}z)
 =\max\sigma\bigl(\operatorname{Re}(e^{-i\theta}a)\bigr).
$$
The same formula holds for $\overline{W(a)}$ in a faithful unital representation. By the Toeplitz--Hausdorff theorem and  {the} equality of support functions, $W_{\mathcal A}(a)=\overline{W(a)}$. We define the essential numerical range relative to ${\R}$ by
$$
 W_e^{{\R}}(A)=W_{{\R}/{\J}}(\pi(A)).
$$
Lemma~\ref{lem:quotient} gives the perturbation formulas used in \cite[Section~5]{BL2016}. We write $W_e(A)$ for the usual essential numerical range when ${\R}={\B}({\H})$.

Bourin \cite[Theorem~2.1]{Bourin2003} proved that $W_e(A)\supseteq\overline{\mathbb D}$ suffices to realize any sequence $(X_n)$ with $\sup_n\|X_n\|<1$ as an operator diagonal. For normal $X_n$, Bourin \cite[Theorem~2.4]{Bourin2003}  {obtained} a pinching under the condition
$$
 \overline{\bigcup_n W(X_n)}\subseteq\operatorname{int}W_e(A).
$$
When $W_e(A)\supseteq\overline{\mathbb D}$, M\"uller and Tomilov's theorem \cite[Theorem~1.3]{MT2019}, in the formulation of \cite[Theorem~1.1(ii)]{MT2026}, gives a pinching under the conditions
$$
 \|X_n\|<1\quad(n\ge1),\qquad \sum_n(1-\|X_n\|)=\infty.
$$

Bourin and Lee \cite{BL2016} used pinchings to study unitary orbits, conditional expectations and trace-preserving maps. 
Conjecture~5.5 asks for an operator diagonal in factors of types $\mathrm{II}_\infty$ and $\mathrm{III}$ when $W_e^{{\R}}(A)\supseteq\overline{\mathbb D}$ and $\sup_n\|X_n\|<1$. 
We obtain exact compressions from Halpern's approximate scalar compressions \cite{Halpern1977} by a contraction mapping. A faithful normal state controls the residual projections $I-\sum_{k\le n}V_kV_k^*$.

Let ${\A}\subseteq{\R}$ be a maximal abelian selfadjoint von Neumann subalgebra (masa). A conditional expectation $E_{{\A}}:{\R}\to{\A}$ means a positive unital linear projection onto ${\A}$. Let $${\U}({\R})=\{U\in{\R}:U^*U=UU^*=I\}$$ be the unitary group of ${\R}$ and ${\U}_{{\R}}(A)=\{UAU^*:U\in{\U}({\R})\}$ be the unitary orbit of $A$. The Dixmier set is the norm-closed convex hull of ${\U}_{{\R}}(A)$.

Bownik and Jasper \cite{BJ2025} study scalar diagonals of noncompact selfadjoint operators and identify the role of the endpoints of the essential spectrum. In type $\mathrm{II}_\infty$ factors, Argerami and Massey \cite[Theorem~5.5]{AM2013} characterize the measure-topology closure of $E_{{\A}}({\U}_{{\R}}(A))$ by majorization for selfadjoint $A$ and a trace-preserving expectation. Kennedy and Skoufranis \cite{KS2015} study the norm closure of such sets for normal operators.

Theorem~\ref{thm:expectation} gives exact attainment by a single conjugate of a possibly nonnormal $A$, under an essential numerical range hypothesis. For positive sources, Dragan and Kaftal \cite{DK2016} obtain decompositions into positive operators under spectral and projection hypotheses.

Loreaux and Weiss \cite[Theorem~3.7]{LW2016} show that every bounded scalar sequence is the diagonal of an idempotent.  Bourin and Lee \cite[Corollary~3.6]{BL2016} give the optimal norm $3$ for an idempotent realizing all strict contractions in a fixed masa of ${\B}({\H})$ by conditional expectation. For radius $\alpha>0$ we obtain the optimal norms $ 2\alpha+1 $ for exact conditional expectations on the open ball and $\alpha+1$ for strong$^*$ limits of sums of two unitary conjugates on the closed ball.

\begin{theorem}\label{thm:main}
Suppose ${\R}$ is a properly infinite factor. Let $A\in{\R}$ and let $(X_n)_{n\ge1}$ be a sequence in ${\R}$. Assume either of the following:
\begin{enumerate}[label=\textup{(\roman*)},leftmargin=*]
\item $W_e^{{\R}}(A)\supseteq\overline{\mathbb D}$, $\|X_n\|<1$ for every $n$, and $\sum_n(1-\|X_n\|)=\infty$;
\item each $X_n$ is normal and the spectra $\sigma(X_n)$ lie in a common compact subset of $\operatorname{int}W_e^{{\R}}(A)$.
\end{enumerate}
Then there are isometries $V_n\in{\R}$ with pairwise orthogonal ranges such that
\begin{equation}\label{eq:main}
 V_n^*AV_n=X_n\quad(n\ge1),\qquad
 \sum_{n\ge1}V_nV_n^*=I
\end{equation}
where the series converges in  {$\mathrm{SOT}$}. 
\end{theorem}

Part (i) above  {gives} a positive answer to Conjecture~5.5 in \cite{BL2016}, since $\sup_n\|X_n\|<1$ implies $\sum_n(1-\|X_n\|)=\infty$. It also applies to strict contractions with $\sup_n\|X_n\|=1$ whenever the same series diverges.

Theorem~\ref{thm:convexball} proved that the Dixmier set of $A$ contains the closed unit ball if and only if $W_e^{{\R}}(A)\supseteq\overline{\mathbb D}$ and this answers Question~4.2 in \cite{BL2016}. Corollary~\ref{cor:orbitlimits} concerns Question~5.1 in  \cite{BL2016} and gives weak operator limits of unitary conjugates and strong$^*$ limits of averages of two conjugates. Theorem~\ref{thm:sumsharp} gives the optimal idempotent norm for strong$^*$ approximation by sums of two conjugates. Theorems~\ref{thm:expectation} and~\ref{thm:expectsharp} give exact attainment under conditional expectations and the corresponding optimal idempotent norm and  {are} related to Question~5.2 in  \cite{BL2016} {.} 

Theorem~\ref{thm:bistochastic} and Corollary~\ref{cor:ultra} answer Question~5.3 in \cite{BL2016} by establishing exact interpolation by trace-preserving maps in factors of type $\mathrm{II}_\infty$.

\section{Pinchings in properly infinite factors}

\subsection{Scalar compressions and orthogonal corners}

\begin{lemma}\label{lem:quotient}
Suppose ${\R}$ is a properly infinite factor {. Let} $A\in{\R}$. In case  $\R$ is of type  $\mathrm I_\infty$ or $\mathrm{II}_\infty$,
\begin{equation}\label{eq:quotient}
 W_e^{{\R}}(A)=\bigcap_{K\in{\J}}\overline{W(A+K)}.
\end{equation}
In case $\R$ is of type $\mathrm{II}_\infty$, the intersection can also be taken over $\mathcal T_\tau$. When $\R$ is of type $\mathrm{III}$, $W_e^{{\R}}(A)=\overline{W(A)}$, and this set also equals the intersection of $\overline{W(A+K)}$ over $K\in\mathcal K({\H})$.
\end{lemma}

\begin{proof}
When $\R$ is of type $\mathrm I_\infty$, this is the usual compact-perturbation formula for the essential numerical range \cite[p.~188]{FSW1972}. When $\R$ is of  {type} $\mathrm{II}_\infty$, for each state $\omega$ of ${\R}/{\J}$,
$$
 \omega(\pi(A))=(\omega\circ\pi)(A+K)\in\overline{W(A+K)}
 \qquad(K\in{\J}).
$$
If $\lambda\notin W_e^{{\R}}(A)$, separate $\lambda$ from $W_e^{{\R}}(A)$ by choosing $\theta$ with $\operatorname{Re}(e^{-i\theta}\lambda)>a$, where $B=\operatorname{Re}(e^{-i\theta}A)$ and $a=\max\sigma(\pi(B))$. For $0<\eta<\operatorname{Re}(e^{-i\theta}\lambda)-a$, set $K_0=-(B-(a+\eta)I)_+$. Functional calculus gives
$$
 \pi(K_0)=-(\pi(B)-(a+\eta)\pi(I))_+=0,\qquad B+K_0\le(a+\eta)I.
$$
Thus $K_0\in{\J}$ and $\lambda\notin\overline{W(A+e^{i\theta}K_0)}$. For each $\theta$, the support function of $\overline{W(A+K)}$ at $\theta$ is continuous in $K$, with Lipschitz constant one. The strict separation therefore persists for a sufficiently close perturbation in $\mathcal T_\tau$.

When $\R$ is of type $\mathrm{III}$, ${\R}\cap\mathcal K({\H})=\{0\}$, since a nonzero compact $T\in{\R}$ would yield a nonzero finite-rank spectral projection of $|T|$. The Calkin quotient map $\pi_{\mathrm c}:{\B}({\H})\to{\B}({\H})/\mathcal K({\H})$ is therefore injective on ${\R}$. By spectral permanence and the type $\mathrm I_\infty$ case,
$$
 W_e^{{\R}}(A)=\overline{W(A)}
 =W_{{\B}({\H})/\mathcal K({\H})}(\pi_{\mathrm c}(A))
 =\bigcap_{K\in\mathcal K({\H})}\overline{W(A+K)}.
\eqno\hbox{\qedsymbol}
$$\let\qed\relax
\end{proof}

\begin{lemma}
\label{lem:scalarcorner}
Suppose ${\R}$ is a properly infinite factor. Let $A\in{\R}$. For each $\lambda\in W_e^{{\R}}(A)$ and $\epsilon>0$, there is an infinite projection $p\in{\R}$ with
\begin{equation}\label{eq:scalarcorner}
 \|p(A-\lambda I)p\|<\epsilon .
\end{equation}
\end{lemma}

\begin{proof}
Since $Z({\R})=\mathbb C I$ and $I\notin{\J}$, the ideal ${\J}$ is central in Halpern's sense and its associated central projection is $P_{{\J}}=I$ \cite[pp.~117--118]{Halpern1977}. The normalized positive center-module maps that vanish on ${\J}$ have the form $T\mapsto\omega(\pi(T))I$ for states $\omega$ of ${\R}/{\J}$. Hence the essential central range is $\{\lambda I:\lambda\in W_e^{{\R}}(A)\}$. By \cite[Theorem~2.2]{Halpern1977}, there exists a projection $p\in\R$ satisfying \eqref{eq:scalarcorner} with $\dim p>\dim\mathcal J$. In a factor this condition means $p\notin{\J}$. Since every finite projection belongs to ${\J}$, the projection $p$ is infinite.
\end{proof}

In the following, we fix a faithful normal state $\varphi$ on ${\R}$, for example, we can assume that  $$\varphi(T)=\sum_{k\ge1}2^{-k}\langle T\xi_k,\xi_k\rangle$$  where $(\xi_k)$  is a dense sequence in the unit sphere of ${\H}$.

\begin{lemma}\label{lem:masa}
Suppose ${\R}$ is a properly infinite factor. Every masa ${\A}\subseteq{\R}$ admits a countable orthogonal partition $I=\sum_jP_j$ in ${\A}$ with each $P_j$ infinite.
\end{lemma}

\begin{proof}
Since ${\R}$ is a von Neumann algebra, it is an AW$^*$-algebra. Applying \cite[Theorem~6.8]{HR2013} to ${\R}$ and ${\A}$, we obtain pairwise orthogonal projections $P_j\in{\A}$ such that $P_j\sim I$ for every $j$ and $\sum_{j\ge1}P_j=I$ strongly.
\end{proof}

\begin{lemma}\label{lem:cut}
Suppose ${\R}$ is a properly infinite factor. Let $e,f\in{\R}$ be infinite projections. For $T\in{\R}$  and   $\eta>0$, there exist  infinite projections $e'\le e$ and $f'\le f$ such that
$$
 f'Te'=0,\qquad \varphi(e-e')<\eta.
$$
\end{lemma}

\begin{proof}
Write $fTe=u|fTe|$ with $r=u^*u\le e$ and $s=uu^*\le f$. If $r$ is finite, then $s\sim r$ is finite and $f-s$ is infinite. Take $e'=e$ and $f'=f-s$, so $f'Te'=(I-s)fTe=0$ and $\varphi(e-e')=0$.

If $r$ is infinite, take a masa  ${\A}_r$ of $r{\R}r$ containing $B=|fTe|$. Apply Lemma~\ref{lem:masa}  to $r{\R}r$ and ${\A}_r$. This gives a partition $(h_k)$ of $r$ into infinite projections commuting with $B$. Since normality gives $\sum_k\varphi(h_k)=\varphi(r) <\infty$, choose $h=h_k$ with $\varphi(h)<\eta$.

Set $e'=e-h$ and $f'=uhu^*$. Then $e'\le e$ and $f'\le uu^*=s\le f$. The projection $e'$ contains $h_l$ for $l\ne k$, and $f'\sim h$. Both are infinite. Since $B=rBr$ and $Bh=hB$,
$$
 f'Te'=uh|fTe|(e-h)
  =uBh(e-h)=0,\qquad
 \varphi(e-e')=\varphi(h)<\eta.
\eqno\hbox{\qedsymbol}
$$\let\qed\relax
\end{proof}

\begin{corollary}\label{cor:blocks}
Suppose ${\R}$ is a properly infinite factor. Let $A\in{\R}$ and $(\lambda_j)$ be a finite or countable family in $W_e^{{\R}}(A)$. Let $\epsilon_j>0$. There exist infinite projections $f_j$ such that
\begin{equation}\label{eq:blocks}
 f_if_j=f_iAf_j=0\quad(i\ne j),\qquad
 \|f_j(A-\lambda_jI)f_j\|<\epsilon_j.
\end{equation}
If a nonempty finite family $f_1,\ldots,f_N$ of such projections lies under a projection $q$, there are infinite projections $e\le q$ and $g_j\le f_j$ such that
\begin{equation}\label{eq:largee}
 \varphi(e)\ge\tfrac12\varphi(q),\qquad eg_j=eAg_j=g_jAe=0\quad(1\le j\le N).
\end{equation}
The $g_j$ satisfy \eqref{eq:blocks} with the same scalars and error bounds.
\end{corollary}

\begin{proof}
Choose $b_j$ by Lemma~\ref{lem:scalarcorner} so that $\|b_j(A-\lambda_jI)b_j\|<\epsilon_j$ and enumerate the pairs $(j,k)$, $k\ge1$, associating each pair $(j,k)$ with $b_j$. Each $b_j$ is properly infinite and has central support $I$, since ${\R}$ is a factor. Apply \cite[Lemma~2.9, p.~127]{Halpern1977} to the resulting sequence of projections and the family $\{I,A,A^*\}$. The lemma provides equivalent nonzero subprojections $d_{j,k}\le b_j$. Its vanishing identities, together with their adjoints, give
$$
d_{j,k}d_{l,m}=d_{j,k}Ad_{l,m}=0\qquad ((j,k)\ne(l,m)).
$$

Take $f_j=\sum_k d_{j,k}$ in the strong operator topology. For each $k$ choose a partial isometry from $d_{j,k}$ to $d_{j,k+1}$. Orthogonality of their initial and final projections makes their strong sum a partial isometry from $f_j$ to $f_j-d_{j,1} <f_j$. Thus $f_j$ is infinite. The zero products pass to the bounded strong sums, and $f_j\le b_j$ gives the norm bound in \eqref{eq:blocks}.

Set $e_0=q$ and $\eta=\varphi(q)/(6N)$. At stage $j$, apply Lemma~\ref{lem:cut} to the current pair, starting from $(e_{j-1},f_j)$, for $T=I,A,A^*$ in succession, with tolerance $\eta$ at each step. Denote the final pair by $(e_j,g_j)$, where $e_j\le e_{j-1}$ and $g_j\le f_j$. All projections remain infinite, since $q\ge f_1$ and each application produces infinite subprojections. The relations persist under compression to subprojections, and the three losses in $\varphi$ sum to less than $3\eta$, so
$$
g_je_j=g_jAe_j=g_jA^*e_j=0,\qquad \varphi(e_{j-1}-e_j)<3\eta.
$$

Put $e=e_N$. Since $e\le e_j$, the three vanishing identities hold with $e$ in place of $e_j$. Taking adjoints gives $eg_j=eAg_j=0$. Also
$$
\varphi(q-e)= {\sum_{j=1}^N}\varphi(e_{j-1}-e_j)<3N\eta=\varphi(q)/2.
$$
Hence $\varphi(e)>\varphi(q)/2$. The relations \eqref{eq:blocks} pass to $g_j\le f_j$.
\end{proof}

\subsection{Correction of nearly scalar compressions}

\begin{lemma}\label{lem:correction}
Suppose ${\R}$ is a properly infinite factor. Let $\lambda_1,\ldots,\lambda_N$ be complex numbers. Suppose that real linear maps $C_j$ from ${\R}$ to the selfadjoint part of ${\R}$ satisfy
$$
\sum_jC_j(W)=0,\qquad
\sum_j\lambda_jC_j(W)=W,\qquad
\|C_j(W)\|\le L\|W\|
$$
for some $L>0$. Fix $\beta>0$. There exist $\delta,\epsilon>0$ depending only on $N,L,\beta$ with the following property. Suppose that $B_j^0\in{\R}$ satisfy $B_j^0\ge\beta I$, $\sum_jB_j^0=I$ and $\sum_j\lambda_jB_j^0=Y_0$. If $Y,A_j\in{\R}$ satisfy $\|Y-Y_0\|\le\delta$ and $\|A_j-\lambda_jI\|\le\epsilon$, then there are positive  {$B_j\in{\R}$} such that
\begin{equation}\label{eq:model}
\sum_jB_j=I,\qquad
\sum_jB_j^{1/2}A_jB_j^{1/2}=Y.
\end{equation}
\end{lemma}

\begin{proof}
Take $\delta=\beta/(8L)$ and $\epsilon=\min\{\delta,\sqrt{2\beta}/(8NL)\}$. For $W\in{\R}$ with $\|W\|\le\epsilon$, set
$$
B_j(W)=B_j^0+C_j(Y-Y_0+W),\qquad D_j=A_j-\lambda_jI.
$$
Since  $C_j(Y-Y_0+W)$ is selfadjoint and $ \|C_j(Y-Y_0+W)\|\le L(\delta+\epsilon)\le\beta/4$, the defining identities give
$$
\tfrac{\beta}{2}I\le B_j(W)\le I,\qquad \sum_jB_j(W)=I,\qquad \sum_j\lambda_jB_j(W)=Y+W.
$$

Define $F(W)=-\sum_jB_j(W)^{1/2}D_jB_j(W)^{1/2}$. Let $b(W):{\H}\to{\H}^N$ be the column with entries $B_j(W)^{1/2}$. Since $b(W)^*b(W)=I$, we have
$$
F(W)=-b(W)^*\operatorname{diag}(D_1,\ldots,D_N)b(W),\qquad \|F(W)\|\le\max_j\|D_j\|\le\epsilon.
$$

For $W,W'\in{\R}$ with $\|W\|,\|W'\|\le\epsilon$, fix $j$ and put $S=B_j(W)^{1/2}$ and $T=B_j(W')^{1/2}$. Then $\sqrt{\beta/2}\,I\le S,T\le I$. Since $S(S-T)+(S-T)T=B_j(W)-B_j(W')$, the derivative of $e^{-tS}(S-T)e^{-tT}$ is $-e^{-tS}(B_j(W)-B_j(W'))e^{-tT}$. Integrating and using exponential decay gives
$$
 S-T=\int_0^\infty e^{-tS}(B_j(W)-B_j(W'))e^{-tT}\,dt.
$$
Consequently,
$$
 \|S-T\|\le\frac{\|B_j(W)-B_j(W')\|}{\sqrt{2\beta}}\le\frac{L}{\sqrt{2\beta}}\|W-W'\|.
$$

 Since $\|S\|,\|T\|\le1$ and $\|D_j\|\le\epsilon$, we have
$$
SD_jS-TD_jT=(S-T)D_jS+TD_j(S-T),\qquad \|SD_jS-TD_jT\|\le2\epsilon\|S-T\|.
$$
Summing over $j$ gives
$$
\|F(W)-F(W')\|\le\frac{2NL\epsilon}{\sqrt{2\beta}}\|W-W'\|\le\tfrac14\|W-W'\|.
$$

Apply the contraction mapping theorem  to $F$ on the closed ball  $\{W\in{\R}:\|W\|\le\epsilon\}$ to obtain $W_*=F(W_*)$, and set $B_j=B_j(W_*)$.  {Then $B_j\ge0$, $\sum_jB_j=I$, and}
$$
\sum_jB_j^{1/2}A_jB_j^{1/2}
=\sum_j\lambda_jB_j+\sum_jB_j^{1/2}D_jB_j^{1/2}
=Y+W_*-F(W_*)=Y.
\eqno\hbox{\qedsymbol}
$$\let\qed\relax
\end{proof}

\begin{lemma}\label{lem:models}
  {With notations as in Theorem~\ref{thm:main}. For each $n\ge1$, there} exist an integer $N\ge3$, scalars $\lambda_1,\ldots,\lambda_N\in W_e^{{\R}}(A)$ and $\delta_n,\epsilon_n>0$ with the following property. If $Y,A_j\in{\R}$, $\|Y-X_n\|\le\delta_n$, and $\|A_j-\lambda_jI\|\le\epsilon_n$ for every $j$, then there are positive $B_j\in{\R}$ satisfying \eqref{eq:model}. We can take $\delta_n=(1-\|X_n\|)/64$ in case (i).  {In case (ii), the integer $N$, the scalars $\lambda_1,\ldots,\lambda_N$} and $\delta_n,\epsilon_n$ can be chosen to be independent of  $n$.
\end{lemma}

\begin{proof}
First consider case (i). For a fixed $n$, set $s=(1+\|X_n\|)/2$ and take $N\ge3$ so that $s\pi/N\le(1-s)/4$. Put $\lambda_j=e^{2\pi ij/N}$ and $Z_0=X_n/s$. Then $\lambda_j\in W_e^{{\R}}(A)$ and $\|Z_0\|<1$. Use the Halmos unitary dilation \cite[proof of Theorem~2]{Halmos1964} in $M_2({\R})$ given by
$$
U=\begin{pmatrix}
Z_0&(I-Z_0Z_0^*)^{1/2}\\
(I-Z_0^*Z_0)^{1/2}&-Z_0^*
\end{pmatrix}.
$$

Assign each point on the unit circle to a nearest $\lambda_j$, breaking ties by the smaller index.  Let $\Delta_j$ be the set of points assigned to $\lambda_j$, and define $P_j=1_{\Delta_j}(U)\in M_2({\R})$. Let $E_j=(P_j)_{11}\in{\R}$ be the $(1,1)$ block of $P_j$, and set $R=X_n-s\sum_j\lambda_jE_j$. Then
$$
\Big\|U-\sum_j\lambda_jP_j\Big\|\le\pi/N,\qquad
E_j\ge0,\quad \sum_jE_j=I,\quad
\|R\|\le s\pi/N\le(1-s)/4.
$$

The real linear maps
$$
C_j(W)=\frac{\overline{\lambda_j}W+\lambda_jW^*}{N}
$$
satisfy the hypotheses of Lemma~\ref{lem:correction} with $L=2/N$, since $|\lambda_j|=1$ and $\sum_j\lambda_j=\sum_j\lambda_j^2=0$. The operators
$$
B_j^0=sE_j+\frac{1-s}{N}I+C_j(R)
$$
satisfy
$$
\sum_jB_j^0=I,\qquad
\sum_j\lambda_jB_j^0=s\sum_j\lambda_jE_j+R=X_n,\qquad
B_j^0\ge\left(\frac{1-s}{N}-\frac{2\|R\|}{N}\right)I
\ge\frac{1-s}{2N}I.
$$
Apply Lemma~\ref{lem:correction} with $Y_0=X_n$, $\beta=(1-s)/(2N)$ and $L=2/N$. This gives the required tolerances $\delta_n,\epsilon_n>0$ and positive solutions of \eqref{eq:model}. Moreover, we may take
$$
\delta_n=\beta/(8L)=(1-s)/32=(1-\|X_n\|)/64.
$$

Now we consider case (ii). Let $G\subset\operatorname{int}K$ be compact with $\sigma(X_n)\subseteq G$ for all $n$, where $K=W_e^{{\R}}(A)$. Choose $0<\sqrt2 h<\operatorname{dist}(G,\mathbb C\setminus\operatorname{int}K)$ and a finite cover
$$
G\subseteq\bigcup_{\ell=1}^m\operatorname{int}Q_\ell,\qquad
Q_\ell=z_\ell+[-h,h]+i[-h,h],\qquad z_\ell\in G.
$$
Taking $P=\operatorname{conv}(\bigcup_\ell Q_\ell)$ gives $G\subset\operatorname{int}P\subseteq P\subset\operatorname{int}K$ by convexity.

Write $\lambda_1,\ldots,\lambda_N$ for the vertices of $P$ and triangulate $P$ using them. The barycentric coordinates $a_j$ in each triangle, set to zero for the other vertices, agree on shared edges. They are continuous on $P$ and satisfy $a_j\ge0$, $\sum_j a_j(z)=1$ and $\sum_j\lambda_j a_j(z)=z$.

Put $c=N^{-1}\sum_j\lambda_j$ and $d=\operatorname{dist}(G,\mathbb C\setminus\operatorname{int}P)>0$. Choose $0<\gamma<1$ such that $\frac{\gamma}{1-\gamma}\max_{z\in G}|z-c|<d$. For every $z\in G$, the point $(z-\gamma c)/(1-\gamma)=z+\frac{\gamma}{1-\gamma}(z-c)$ lies in $P$. The  continuous functions $b_j:G\to\mathbb R$ defined by $$
b_j(z)=\frac{\gamma}{N}+(1-\gamma)a_j\!\left(\frac{z-\gamma c}{1-\gamma}\right)
$$
satisfy $b_j\ge\gamma/N$, $\sum_j b_j=1$, and $\sum_j\lambda_j b_j(z)=z$ on $G$.  For each $n$, continuous functional calculus gives positive operators $B_{j,n}^0=b_j(X_n)\in{\R}$ satisfying
$$
 B_{j,n}^0\ge\frac{\gamma}{N}I,\qquad
\sum_jB_{j,n}^0=I,\qquad
\sum_j\lambda_jB_{j,n}^0=X_n.
$$

For the real linear maps of Lemma~\ref{lem:correction}, choose three noncollinear vertices. The real matrix with their columns $(1,\operatorname{Re}\lambda_j,\operatorname{Im}\lambda_j)^{\mathsf T}$ is invertible. Hence there are real $u_j,v_j$, zero at the other vertices, with
$$
\sum_j u_j=\sum_j v_j=0,\qquad
\sum_j\lambda_j u_j=1,\qquad
\sum_j\lambda_j v_j=i.
$$
Set $C_j(W)=u_j\operatorname{Re}W+v_j\operatorname{Im}W$. With $L=\max_j(|u_j|+|v_j|)>0$, the maps $C_j$ satisfy the hypotheses of Lemma~\ref{lem:correction}. Applying it with $Y_0=X_n$ and $\beta=\gamma/N$ gives positive $B_j\in{\R}$ satisfying \eqref{eq:model},  with tolerances $\delta,\epsilon$ independent of $n$.
\end{proof}

Now we are in a position to give the proof of our main result.

\begin{proof}[Proof of Theorem~\ref{thm:main}]
Choose $\lambda_{n,j}$ for $1\le j\le N_n$ and $\delta_n,\epsilon_n>0$ as in Lemma~\ref{lem:models}. Apply Corollary~\ref{cor:blocks} to the family $(\lambda_{n,j})_{n,j}$ with $\epsilon_n$, obtaining projections $f_{n,j}$. Put
$$
r_n=\sum_{k>n}\sum_{j=1}^{N_k}f_{k,j},\qquad n\ge0.
$$
The sum converges strongly, and $r_n\downarrow0$. In particular, $\varphi(r_n)\to0$.

Fix $n$ and let $g_j\le f_{n,j}$ be infinite. Choose isometries $w_j\in{\R}$ with $w_jw_j^*=g_j$. The compressions $A_j=w_j^*Aw_j$ satisfy $\|A_j-\lambda_{n,j}I\|<\epsilon_n$. If  $Y\in{\R}$ satisfies $\|Y-X_n\|\le\delta_n$, use Lemma~\ref{lem:models} to choose positive $B_j\in{\R}$ satisfying \eqref{eq:model} and put $z=\sum_jw_jB_j^{1/2}$. The orthogonality of the ranges and the relations $g_iAg_j=0$ for $i\ne j$ give
$$
z^*z=I,\qquad
z^*Az=\sum_jB_j^{1/2}A_jB_j^{1/2}=Y,\qquad
zz^*\le\sum_jg_j.
$$

Set $M=\|A\|$ and $C_0=\sup_n\|X_n\|$. In (i) we have $C_0\le1$. In (ii), normality and the common compact set give $C_0<\infty$. For each $n$ put
$$
t_n=\frac{\delta_n}{2(M+C_0+\delta_n)},\qquad
\frac{t_n(M+C_0)}{1-t_n}\le\delta_n.
$$
In (i), $C_0\le1$ and $\delta_n=(1-\|X_n\|)/64$, so
$$
t_n\ge\frac{1-\|X_n\|}{128(M+1+1/64)},\qquad
\sum_nt_n=\infty.
$$
In (ii),  choose $\delta_n$ independently of $n$. Then $t_n$ is a positive constant, also giving $\sum_nt_n=\infty$.

Start with $q_0=I\ge r_0$. At stage $n$, suppose $q_{n-1}=I-\sum_{k<n}V_kV_k^*\ge r_{n-1}$. Since $r_n\le r_{n-1}$, the difference $q_{n-1}-r_n$ is a projection and
$$
q=q_{n-1}-r_n\ge r_{n-1}-r_n=\sum_jf_{n,j},
$$
so Corollary~\ref{cor:blocks} supplies $e$ and $g_j$ satisfying \eqref{eq:largee}.

Write $t=t_n$ and set $D=(I-te)^{1/2}$, $S=D^{-1}$ and $Y=S(X_n-teAe)S$. Since $\|S\|=(1-t)^{-1/2}$ and $\|S-I\|=\|S\|-1$, we have
$$
\|Y-X_n\|\le
\|S-I\|\,\|X_n\|(\|S\|+1)+t\|S\|^2\|A\|
\le\frac{t(C_0+M)}{1-t}\le\delta_n.
$$
Take the isometry $z$ constructed for $Y$ and the $g_j$ above. Set
$$
V_n^\pm=\pm\sqrt t\,e+zD.
$$
By \eqref{eq:largee} and $zz^*\le\sum_jg_j$, we have $ez=eAz=z^*Ae=0$. Consequently,
$$
(V_n^\pm)^*V_n^\pm=te+D^2=I,\qquad
(V_n^\pm)^*AV_n^\pm=teAe+DYD=X_n.
$$
Set $p_n^\pm=V_n^\pm(V_n^\pm)^*$. Since $qe=e$ and $qz=z$,
$$
p_n^\pm\le q,\qquad
\tfrac12(p_n^++p_n^-)=te+zD^2z^*\ge te.
$$
Choose $V_n\in\{V_n^+,V_n^-\}$ with $\varphi(V_nV_n^*)=\max\{\varphi(p_n^+),\varphi(p_n^-)\}$. Then $p_n=V_nV_n^*$ satisfies
\begin{equation}\label{eq:mass-step}
\varphi(p_n)\ge t_n\varphi(e)
\ge\tfrac{t_n}{2}\varphi(q_{n-1}-r_n)
=\tfrac{t_n}{2}\bigl(\varphi(q_{n-1})-\varphi(r_n)\bigr).
\end{equation}
Since $p_n\le q$, the projection $p_n$ is orthogonal to the preceding range projections, and $q_n=q_{n-1}-p_n\ge r_n$.

Let $q_\infty=\bigwedge_nq_n$. If $a=\varphi(q_\infty)>0$, take $n_0$ so that $\varphi(r_n)<a/2$ for $n\ge n_0$. Since $\varphi(q_{n-1})\ge a$, \eqref{eq:mass-step} gives $\varphi(p_n)\ge at_n/4$ for $n\ge n_0$. Therefore
$$
1\ge\sum_n\varphi(p_n)\ge\frac a4\sum_{n\ge n_0}t_n=\infty,
$$
a contradiction. Faithfulness gives $q_\infty=0$. As $q_n\downarrow q_\infty$ strongly, $\sum_{k\le n}p_k=I-q_n$ converges strongly to $I$.
\end{proof}

\begin{example}\label{ex:pinching-divergence}
Fix a real sequence $(c_n)$ with $0\le c_n<1$. If every $A$ with $W_e^{{\R}}(A)\supseteq\overline{\mathbb D}$ has  {an} operator diagonal $(c_nI)$, then $\sum_n(1-c_n)=\infty$. To see this, suppose that $\operatorname{Re}A\le I$ and that \eqref{eq:main} holds with $X_n=c_nI$. For $B=I-\operatorname{Re}A$ and $p_n=V_nV_n^*$, we have
$$
 B=\sum_n B^{1/2}p_nB^{1/2}\ \text{strongly},\qquad
 \|B^{1/2}p_nB^{1/2}\|=\|p_nBp_n\|=1-c_n.
$$
Therefore $\|B\|\le\sum_n(1-c_n)$.

Choose an orthogonal partition $(q_k)$ of $I$ into infinite projections and a sequence $(\zeta_k)$ dense in the unit circle with $\zeta_k\ne1$. The strong sum $U=\sum_k\zeta_k q_k$ is unitary. Since $q_k\sim I$, each $q_k$ lies outside ${\J}$, and
$$
 \pi(U)\pi(q_k)=\zeta_k\pi(q_k),\qquad \pi(q_k)\ne0.
$$
Hence $\sigma(\pi(U))$ is the unit circle, $W_e^{{\R}}(U)=\overline{\mathbb D}$ and $\|I-\operatorname{Re}U\|=2$. In particular, $c_n=1-2^{-n}$ gives $\sum_n(1-c_n)=1<2$, so $(c_nI)$ cannot be an operator diagonal of $U$.

For a general sequence $0\le c_n<1$ with $\sum_n(1-c_n)<\infty$, choose an infinite projection $p$ with $I-p$ infinite. Construct a unitary $U_0$ in the corner $(I-p){\R}(I-p)$ as above and set $A=U_0-bp$, where $b>\sum_n(1-c_n)$. The infinite spectral projections of $U_0$ give points of $\sigma(\pi(A))$ dense in the unit circle, so $W_e^{{\R}}(A)\supseteq\overline{\mathbb D}$. Since $\operatorname{Re}A\le I$ and $(I-\operatorname{Re}A)p=(1+b)p$, we have $\|I-\operatorname{Re}A\|\ge1+b>\sum_n(1-c_n)$. This rules out \eqref{eq:main}.
\end{example}

\begin{example}\label{ex:pinching-boundary}
With the unitary $U$ as in Example~\ref{ex:pinching-divergence}. Put $B=I-\operatorname{Re}U$. Then $\ker B=\{0\}$ since $1-\operatorname{Re}\zeta_k>0$  {for every $k$}. If $V$ is an isometry, then
$$
 V^*UV=I\ \Longrightarrow\ V^*BV=0\ \Longrightarrow\ B^{1/2}V=0\ \Longrightarrow\ V=0 .
$$
Thus the divergent sum does not suffice for $X_1=I$ and $X_n=0$ for $n\ge2$.
\end{example}

\section{Sums in a unitary orbit}

\subsection{Weak limits and averages of two conjugates}

\begin{proposition}\label{prop:single}
Suppose ${\R}$ is a properly infinite factor. Let $A,Y\in{\R}$ and let $v\in{\R}$ be an isometry with $v^*Av=Y$. Then $Y$ is a weak operator limit of a sequence of unitary conjugates of $A$ and a strong$^*$ operator limit of a sequence of averages of two such conjugates.
\end{proposition}

\begin{proof}
The proof of \cite[Lemma~1]{RD1966} puts $v$ in the weak operator closure of the unitaries of ${\R}$. Since the unit ball is metrizable in $\mathrm{WOT}$, there are unitaries $w_n\to v$ in $\mathrm{WOT}$. The identity
$$
 \|(w_n-v)\xi\|^2=2\|\xi\|^2-2\operatorname{Re}\langle w_n\xi,v\xi\rangle
$$
gives strong convergence. For $\xi,\eta\in{\H}$, we have
$$
 \langle w_n^*Aw_n\xi,\eta\rangle=\langle Aw_n\xi,w_n\eta\rangle\longrightarrow\langle Y\xi,\eta\rangle.
$$

Put $p=vv^*$, $q=I-p$, and $s=2p-I$. Then $s$ is a selfadjoint unitary, and
$$
 B=\tfrac12(A+sAs)=vYv^*+qAq.
$$
Write $a_n=w_n^*v$ and $q_n=w_n^*qw_n$. The identity $\|(a_n-I)\xi\|=\|(v-w_n)\xi\|$ shows that $a_n\to I$ strongly. Also $a_n^*=v^*w_n\to I$ strongly. Since multiplication is jointly strongly continuous on bounded sets, $q_n=I-a_na_n^*\to0$ strongly. Now
$$
 w_n^*Bw_n=a_nYa_n^*+q_nw_n^*Aw_nq_n.
$$
The first term converges to $Y$ in $\mathrm{SOT}^*$. For $T=A,A^*$,
$$
 \|q_nw_n^*Tw_nq_n\xi\|\le\|A\|\|q_n\xi\|\longrightarrow0 .
$$
This yields $\tfrac12(w_n^*Aw_n+w_n^*sAsw_n)\xrightarrow{\mathrm{SOT}^*}Y$.
\end{proof}

\begin{corollary}\label{cor:orbitlimits}
Suppose ${\R}$ is a properly infinite factor. Let $A,X\in{\R}$. Suppose that $W_e^{{\R}}(A)\supseteq\overline{\mathbb D}$ and $\|X\|\le1$. There are unitaries $U_n,Z_n,W_n\in{\R}$ such that
$$
 W_nAW_n^*\xrightarrow{\mathrm{WOT}}X,\qquad
 \tfrac12(U_nAU_n^*+Z_nAZ_n^*)\xrightarrow{\mathrm{SOT}^*}X.
$$
\end{corollary}

\begin{proof}
If $\|X\|<1$, apply Theorem~\ref{thm:main}(i) to the constant sequence with value $X$ and use Proposition~\ref{prop:single}. For $\|X\|\le1$, put $X_k=(1-1/k)X$. Since $W_e^{{\R}}(A)\supseteq\overline{\mathbb D}$, we have $\|A\|\ge1$. Let $d_{\mathrm w}$ and $d_{\mathrm s^*}$ be metrics for $\mathrm{WOT}$ and $\mathrm{SOT}^*$ on the ball of radius $\|A\|$. Since $\|X_k\|<1$, choose a unitary conjugate $B_k$ and an average $C_k$ of two unitary conjugates of $A$ such that
$$
 d_{\mathrm w}(B_k,X_k)<1/k,\qquad d_{\mathrm s^*}(C_k,X_k)<1/k .
$$
Since $X_k\to X$ in norm, the triangle inequality gives $B_k\to X$ in $\mathrm{WOT}$ and $C_k\to X$ in $\mathrm{SOT}^*$. In type $\mathrm I_\infty$, these conclusions were obtained in \cite[Corollaries~2.1 and~2.2]{BL2016}.
\end{proof}

\begin{lemma}\label{lem:idempotentbound}
Every nonzero idempotent $Q\in{\B}({\H})$ satisfies
$$
 \operatorname{Re}Q\ge\tfrac12(1-\|Q\|)I.
$$
For $a\ge0$, let $M_a=\left(\begin{smallmatrix}1&a\\0&0\end{smallmatrix}\right)$. Let  ${\R}$ be a properly infinite factor. Embed $M_2(\mathbb C)$ unitally in ${\R}$ using two equivalent infinite projections summing to $I$. The image $Q$ of $M_a$ satisfies $\|Q\|=\sqrt{1+a^2}$, and the support function of $W_e^{{\R}}(Q)=W(M_a)$ is
\begin{equation}\label{eq:ellipse}
 h_Q(\theta)=\tfrac12\big(\cos\theta+\sqrt{\cos^2\theta+a^2}\big).
\end{equation}
\end{lemma}

\begin{proof}
On $\operatorname{ran}Q\oplus(\operatorname{ran}Q)^\perp$, write $Q=\left(\begin{smallmatrix}I&C\\0&0\end{smallmatrix}\right)$. The identities
$$
 QQ^*=\operatorname{diag}(I+CC^*,0),\qquad
 (2\operatorname{Re}Q-I)^2=\operatorname{diag}(I+CC^*,I+C^*C)
$$
give $\|2\operatorname{Re}Q-I\|^2=\|Q\|^2=1+\|C\|^2$. The lower bound follows since $2\operatorname{Re}Q-I$ is selfadjoint. The bound also follows from the numerical range formula in \cite[Lemma~4.1 and Proposition~4.2]{CTW2003}.

The quotient map is faithful on the unital copy of $M_2(\mathbb C)$ by simplicity. Since $M_aM_a^*=\operatorname{diag}(1+a^2,0)$ and
$$
 \operatorname{Re}(e^{-i\theta}M_a)
 =\begin{pmatrix}
 \cos\theta & ae^{-i\theta}/2\\ ae^{i\theta}/2 & 0
 \end{pmatrix},
$$
the norm and the larger eigenvalue give the stated formulas.
\end{proof}

\begin{theorem}\label{thm:sumsharp}
Suppose ${\R}$ is a properly infinite factor. For every $\alpha>0$ there is an idempotent $Q\in{\R}$ with $\|Q\|=\alpha+1$ such that every $X\in{\R}$ of norm at most $\alpha$ is a strong$^*$ operator limit of a sequence of sums of two unitary conjugates of $Q$. The norm $\alpha+1$ is optimal.
\end{theorem}

\begin{proof}
Take $a=\sqrt{\alpha(\alpha+2)}$ in Lemma~\ref{lem:idempotentbound}. Since the right-hand side of \eqref{eq:ellipse} is increasing in $\cos\theta$, we have
$$
 \|Q\|=\alpha+1,\qquad
 \min_\theta h_Q(\theta)=h_Q(\pi)=\alpha/2,\qquad
 W_e^{{\R}}(Q)\supseteq(\alpha/2)\overline{\mathbb D}.
$$
Fix $X\in{\R}$ with $\|X\|\le\alpha$. Apply Corollary~\ref{cor:orbitlimits} to $2Q/\alpha$ and $X/\alpha$ to obtain two sequences of unitaries $(U_n)$ and $(Z_n)$ in ${\R}$ such that
$$
 \frac1\alpha(U_nQU_n^*+Z_nQZ_n^*)
 \xrightarrow{\mathrm{SOT}^*}X/\alpha.
$$

For an idempotent $E$ with the stated property, take $X=-\alpha I$.  By this property, choose two sequences of unitaries $(U_n)$ and $(Z_n)$ in ${\R}$ such that
$$
  U_nEU_n^*+Z_nEZ_n^*
 \xrightarrow{\mathrm{SOT}^*}-\alpha I. $$
Then $E\ne0$, and Lemma~\ref{lem:idempotentbound} gives
$$
 \operatorname{Re}(U_nEU_n^*+Z_nEZ_n^*)
 \ge(1-\|E\|)I.
$$
Take the limit in the quadratic forms to obtain $-\alpha\ge1-\|E\|$, or $\|E\|\ge\alpha+1$.
\end{proof}

\begin{remark}\label{rem:sum-prior}
Existence of idempotent $Q$ of Theorem 3.4 in type $\mathrm I_\infty$  {factors} was established in \cite[Corollary~2.5]{BL2016}.
\end{remark}

\subsection{The Dixmier set}

Write $D_{{\R}}(A)=\overline{\operatorname{conv}}^{\|\cdot\|}{\U}_{{\R}}(A)$ for the Dixmier set of $A$.  Since ${\R}$ acts on a separable Hilbert space, it is $\sigma$-finite. Halpern's results \cite[Theorem~4.16 and Corollary~4.17]{Halpern1972} give
\begin{equation}\label{eq:dixmier-scalar}
 D_{{\R}}(A)\cap\mathbb C I
 =\{\lambda I:\lambda\in W_e^{{\R}}(A)\}.
\end{equation}
Mootoo and Skoufranis \cite{MS2024} describe closed convex hulls of joint unitary orbits in continuous matrix algebras by joint majorization. Here the source is a single, possibly nonnormal element of a factor. Question~4.2 in \cite{BL2016} asks whether $W_e^{{\R}}(A)\supseteq\overline{\mathbb D}$ and $\|X\|<1$ can hold with $X\notin D_{{\R}}(A)$ for $A,X\in{\B}({\H})$.

\begin{theorem}\label{thm:convexball}
Suppose ${\R}$ is a properly infinite factor. Let $A\in{\R}$. Every normal operator $Y\in{\R}$ with $\sigma(Y)\subseteq W_e^{{\R}}(A)$ belongs to $D_{{\R}}(A)$. In particular, $D_{{\R}}(A)$ contains the closed unit ball if and only if $W_e^{{\R}}(A)$ contains $\overline{\mathbb D}$.
\end{theorem}

\begin{proof}
First suppose that $Y$ has finite spectrum, with spectral decomposition $Y=\sum_{j=1}^m\lambda_jF_j$. A finite orthogonal sum of finite projections is finite. Since $\sum_jF_j=I$ is infinite, we may relabel so that $F_m$ is infinite. Fix $\epsilon>0$ and choose orthogonal infinite $E_j$ from Corollary~\ref{cor:blocks} with $\|E_j(A-\lambda_j I)E_j\|<\epsilon$.  For $j<m$, choose an isometry $w_j\in{\R}$ with $w_jw_j^*=E_j$ and set $P_j=w_jF_jw_j^*$. Then $P_j\le E_j$ and $P_j\sim F_j$. Put $P_m=I-\sum_{j<m}P_j\ge E_m$.  Both $P_m$ and $F_m$ are infinite, so $P_m\sim F_m$. Put $\omega=e^{2\pi i/m}$ and $V=\sum_j\omega^jP_j$. Since $m^{-1}\sum_{k=0}^{m-1}\omega^{k(i-j)}=\delta_{ij}$,
$$
 B:=\frac1m\sum_{k=0}^{m-1}V^kAV^{-k}
 =\sum_jP_jAP_j\in D_{{\R}}(A).
$$
For $j<m$, $\|P_j(B-\lambda_jI)P_j\|<\epsilon$.

Put $E=E_m$ and $q=P_m-E$. If $q=0$, the same error bound holds for $j=m$. If $q\ne0$, average in $P_m{\R}P_m$ using the unitary $E-q$:
$$
 \tfrac12\bigl(P_mAP_m+(E-q)A(E-q)\bigr)=EAE+qAq.
$$
For each $N\ge1$, choose orthogonal infinite projections $H_0,\ldots,H_N\le P_m$. For $1\le k\le N$, transfer $q$ into $H_k\sim I$ to obtain $q_k\le H_k$ with $q_k\sim q$. Since $P_m-q_k\ge H_0$, we also have $P_m-q_k\sim E$. Adding partial isometries implementing $q\sim q_k$ and $E\sim P_m-q_k$, we obtain a unitary $u_k$ of $P_m{\R}P_m$ with $u_kqu_k^*=q_k$. Orthogonality gives
$$
 \left\|\sum_{k=1}^N u_k(qAq-\lambda_mq)u_k^*\right\|
 =\max_{1\le k\le N}\|u_k(qAq-\lambda_mq)u_k^*\|
 =\|qAq-\lambda_mq\|.
$$
Therefore
$$
 \left\|\frac1N\sum_{k=1}^N
 u_k(EAE+qAq-\lambda_mP_m)u_k^*\right\|
 \le \|EAE-\lambda_mE\|
 +\frac{\|qAq-\lambda_mq\|}{N}
 <\epsilon+\frac{\|A\|+|\lambda_m|}{N}.
$$
Extend $E-q$ and each $u_k$ by $I-P_m$. The set $D_{{\R}}(A)$ is convex and invariant under unitary conjugation.  First average $B$ with its conjugate by the extended unitary $E-q$, and then average the resulting operator over conjugation by the extended unitaries $u_1,\ldots,u_N$. This gives a block diagonal $B_N\in D_{{\R}}(A)$ with compressions $P_jB_NP_j=P_jAP_j$ for $j<m$ and with the preceding bound on the last block. Choose partial isometries $v_j$ with $v_j^*v_j=P_j$ and $v_jv_j^*=F_j$. Their sum $v$ is unitary, and
$$
 vB_Nv^*\in D_{{\R}}(A),\qquad
 \|vB_Nv^*-Y\|
 =\max_j\|P_jB_NP_j-\lambda_jP_j\|
 \le\epsilon+\frac{\|A\|+|\lambda_m|}{N}.
$$
The same bound holds with $B_N=B$ when $q=0$. Let $N\to\infty$ and then $\epsilon\downarrow0$.

For  {a} general normal operator $Y$, we can approximate $Y$ in norm by elements with finite spectrum using the spectral measure of $Y$, choosing each value in $\sigma(Y)$. If $W_e^{{\R}}(A)\supseteq\overline{\mathbb D}$, this places every unitary of ${\R}$ in $D_{{\R}}(A)$. The Russo--Dye theorem \cite[Theorem~1]{RD1966} then gives the closed unit ball. Conversely, if the ball is contained in $D_{{\R}}(A)$, its scalar operators $\lambda I$ with $|\lambda|\le1$ give $\overline{\mathbb D}\subseteq W_e^{{\R}}(A)$ by \eqref{eq:dixmier-scalar}.
\end{proof}

\subsection{Exact conditional expectations}

Let ${\A}$ be a masa of ${\R}$ and let $E_{{\A}}$ be a conditional expectation onto ${\A}$. Then (see \cite{Tomiyama1957})
$$
 E_{{\A}}(D_1TD_2)=D_1E_{{\A}}(T)D_2
 \qquad(D_1,D_2\in{\A},\ T\in{\R}).
$$

\begin{theorem}\label{thm:expectation}
Suppose ${\R}$ is a properly infinite factor. Let $A\in{\R}$ and ${\A}$ be a masa. Let $E_{{\A}}:{\R}\to{\A}$ be a conditional expectation (possibly nonnormal). If $X\in{\A}$ satisfies $\sigma(X)\subseteq\operatorname{int}W_e^{{\R}}(A)$, then there is a unitary $U\in{\R}$ with
$$
 E_{\A}(UAU^*)=X.
$$
\end{theorem}

\begin{proof}
The following construction applies in types $\mathrm I_\infty$, $\mathrm{II}_\infty$, and $\mathrm{III}$. Choose pairwise orthogonal infinite projections $P_j\in{\A}$ as in Lemma~\ref{lem:masa}  with $\sum_jP_j=I$ strongly and isometries $W_j$ with $W_jW_j^*=P_j$. Each $P_j$ reduces $X$, so $X_j=W_j^*XW_j$ is normal. If $\lambda\notin\sigma(X)$, then $W_j^*(X-\lambda I)^{-1}W_j$ inverts $X_j-\lambda I$. Thus $\sigma(X_j)\subseteq\sigma(X)$, a compact subset of $\operatorname{int}W_e^{{\R}}(A)$. Apply Theorem~\ref{thm:main}(ii) to obtain isometries $V_j$ with pairwise orthogonal range projections such that $V_j^*AV_j=X_j$ and $\sum_jV_jV_j^*=I$.

Set $U=\sum_jW_jV_j^*$ in $\mathrm{SOT}$. The terms have pairwise orthogonal initial and final projections, so the series and its adjoint converge strongly. In particular,
$$
 U^*U=\sum_jV_jV_j^*=I,\qquad
 UU^*=\sum_jP_j=I,\qquad
 P_jU=W_jV_j^*.
$$
Thus
\begin{equation}\label{eq:masa-blocks}
 P_jUAU^*P_j=W_jX_jW_j^*=P_jXP_j.
\end{equation}
By bimodularity and the fact that $E_{{\A}}$ fixes ${\A}$,
$$
 P_jE_{{\A}}(UAU^*)P_j
 =E_{{\A}}(P_jUAU^*P_j)=P_jXP_j.
$$
The operators $E_{{\A}}(UAU^*)$ and $X$ belong to ${\A}$. Their difference commutes with each $P_j$ and vanishes on $P_j{\H}$ by the displayed identity. Since the projections sum to $I$ strongly, the difference vanishes on ${\H}$. The same $U$ works for every conditional expectation onto ${\A}$. In type $\mathrm I_\infty$, the expectation identity was obtained in \cite[Corollary~3.3]{BL2016}.
\end{proof}

\begin{theorem}\label{thm:expectsharp}
Suppose ${\R}$ is a properly infinite factor. For every $\alpha>0$, there is an idempotent $Q\in{\R}$ with $\|Q\|=2\alpha+1$ such that for every masa ${\A}$, every conditional expectation $E_{{\A}}:{\R}\to{\A}$, and every $X\in{\A}$ of norm less than $\alpha$, there is a unitary $U\in{\R}$ with $E_{{\A}}(UQU^*)=X$. Even for a fixed masa and expectation, any idempotent that realizes all such targets has norm at least $2\alpha+1$.
\end{theorem}

\begin{proof}
Take $a=2\sqrt{\alpha(\alpha+1)}$ in Lemma~\ref{lem:idempotentbound}. Then $\|Q\|=2\alpha+1$ and $\min_\theta h_Q(\theta)=h_Q(\pi)=\alpha$. If $X\in{\A}$ and $\|X\|<\alpha$, then $\sigma(X)\subseteq\alpha\mathbb D\subseteq\operatorname{int}W_e^{{\R}}(Q)$. Apply Theorem~\ref{thm:expectation}.

For the lower bound let $E$ be an idempotent with the asserted property for a fixed masa ${\A}$ and conditional expectation $E_{{\A}}$ and choose $X=-rI$ with $0<r<\alpha$. Choose a unitary $U\in{\R}$ with $E_{{\A}}(UEU^*)=-rI$. Then $E\ne0$. The expectation is positive, unital and preserves adjoints. Apply $E_{{\A}}$ to the bound on the real part in Lemma~\ref{lem:idempotentbound} to obtain
$$
 -rI=E_{{\A}}(\operatorname{Re}(UEU^*))
 \ge\tfrac12(1-\|E\|)I.
$$
Letting $r$ increase to $\alpha$ gives $\|E\|\ge2\alpha+1$.
\end{proof}

\begin{remark}\label{rem:expect-prior}
For $\alpha=1$ in type $\mathrm I_\infty$, the sharp bound $\|Q\|=3$ is given in \cite[Corollary~3.6]{BL2016}.
\end{remark}

\section{Trace-preserving maps on factors of  type $\mathrm{II}_\infty$}
In this section we assume that ${\R}$ is a factor of type $\mathrm{II}_\infty$, with the faithful normal semifinite trace $\tau$ fixed above. Recall that ${\J}=\overline{\mathcal T_\tau}^{\|\cdot\|}$. A linear map $\Phi:{\R}\to{\R}$ is trace preserving if $\Phi(\mathcal T_\tau)\subseteq\mathcal T_\tau$ and $\tau(\Phi(T))=\tau(T)$ for every $T\in\mathcal T_\tau$.

\begin{theorem}\label{thm:bistochastic}
Suppose ${\R}$ is a factor of type $\mathrm{II}_\infty$. For $A\in{\R}$, the following are equivalent.
\begin{enumerate}[label=\textup{(\roman*)},leftmargin=*]
\item $W_e^{{\R}}(A)\supseteq\overline{\mathbb D}$.
\item For every $X\in{\R}$ with $\|X\|<1$, there is a unital trace-preserving positive linear map $\Phi:{\R}\to{\R}$ such that $\Phi(A)=X$.
\end{enumerate}
In (ii) we may choose $\Phi$ normal, completely positive, and sequentially continuous in the strong and weak operator topologies.
\end{theorem}

\begin{proof}
Assume (i). If $Y\in{\R}$ is normal and $\|Y\|<1$, then $\sigma(Y)\subseteq\mathbb D\subseteq\operatorname{int}W_e^{{\R}}(A)$. Choose a masa containing $Y$ and use the construction of \eqref{eq:masa-blocks} in the proof of Theorem~\ref{thm:expectation}, with $X=Y$. For the resulting unitary $U$ and partition $(P_j)$, define
\begin{equation}\label{eq:tracemap}
 \Phi_Y(T)=\sum_jP_jUTU^*P_j
 =J^*\Big(\bigoplus_jUTU^*\Big)J,\qquad
 J\xi=(P_j\xi)_j.
\end{equation}
Since $\sum_j\|P_j\xi\|^2=\|\xi\|^2$, the map $J:{\H}\to\bigoplus_j{\H}$ is an isometry. If $Q_m$ projects onto the first $m$ summands, then $Q_mJ\xi\to J\xi$. Thus the partial sums in \eqref{eq:tracemap} converge strongly to the compression of the normal unital $*$-representation $T\mapsto\bigoplus_jUTU^*$. In particular, $\Phi_Y$ is normal, unital and completely positive.

By \eqref{eq:masa-blocks}, $\Phi_Y(A)=Y$. For $T\ge0$, both series in the trace computation below have positive summands, and $\sum_jT^{1/2}U^*P_jUT^{1/2}=T$ strongly. Traciality and normality give
$$
 \tau(\Phi_Y(T))
 =\sum_j\tau(P_jUTU^*P_j)
 =\sum_j\tau(T^{1/2}U^*P_jUT^{1/2})
 =\tau(T).
$$
The equalities hold in $[0,\infty]$. For $T\in\mathcal T_\tau$, the positive and negative parts of $\operatorname{Re}T$ and $\operatorname{Im}T$ have finite trace. Their images under $\Phi_Y$ have the same traces, so $\Phi_Y(T)\in\mathcal T_\tau$ and $\tau(\Phi_Y(T))=\tau(T)$.

For a strict contraction $X$, choose $\|X\|<r<1$ and an integer $m\ge3$ with $\|X/r\|<1-2/m$. By Kadison and Pedersen's theorem \cite[Theorem~1, p.~251]{KP1985}, there are unitaries $U_1,\ldots,U_m\in{\R}$ such that
$$
 \frac{X}{r}=\frac1m\sum_{\ell=1}^mU_\ell.
$$
Each $rU_\ell$ is normal and has norm $r<1$.  {Define}
$$
\Phi=\frac1m\sum_{\ell=1}^m\Phi_{rU_\ell}.
$$
 {Then $\Phi$ is} a normal, unital, completely positive and trace-preserving map  {satisfying}
$$
\Phi(A)=\frac{r}{m}\sum_{\ell=1}^mU_\ell=X.
$$

Every $\mathrm{WOT}$-convergent sequence is norm bounded. On norm-bounded sets $\mathrm{WOT}$ agrees with the ultraweak topology, so normality gives $\mathrm{WOT}$ sequential continuity. If $Z_n=T_n-T\xrightarrow{\mathrm{SOT}}0$, then
$$
 \|Z_n^*Z_n\xi\|
 \le\big(\sup_k\|Z_k\|\big)\|Z_n\xi\|
 \longrightarrow0
 \qquad(\xi\in{\H}).
$$
Consequently, Schwarz's inequality and $\mathrm{WOT}$ sequential continuity give
$$
 \|\Phi(Z_n)\xi\|^2
 \le\langle\Phi(Z_n^*Z_n)\xi,\xi\rangle
 \longrightarrow0
 \qquad(\xi\in{\H}).
$$

Conversely, a unital positive trace-preserving map $\Phi$ is bounded and preserves $\mathcal T_\tau$, so $\Phi({\J})\subseteq{\J}$. The induced map $\dot\Phi(\pi(T))=\pi(\Phi(T))$ is unital and positive, since every positive quotient element has a positive lift. For every state $\omega$ on the quotient, $\omega\circ\dot\Phi$ is also a state, and
$$
 \omega(\pi(\Phi(A)))
 =(\omega\circ\dot\Phi)(\pi(A))
 \in W_e^{{\R}}(A).
$$
Thus $W_e^{{\R}}(\Phi(A))\subseteq W_e^{{\R}}(A)$. Applying (ii) with $X=\lambda I$ for $|\lambda|<1$ and using closedness gives (i).
\end{proof}

\begin{lemma}\label{lem:similarity}
Suppose ${\R}$ is a factor of type $\mathrm{II}_\infty$. Let $A\in{\R}$ with $\pi(A)\notin\mathbb C\pi(I)$. For every $R>0$ there is an invertible $L\in{\R}$ such that
$$
 W_e^{{\R}}(LAL^{-1})\supseteq R\overline{\mathbb D}.
$$
\end{lemma}

\begin{proof}
Choose distinct $a,b\in W_e^{{\R}}(A)$. Such points exist because states separate selfadjoint elements and hence an element with singleton numerical range is scalar. For $s>0$ set
$$
 S=\begin{pmatrix}1&s\\0&1\end{pmatrix},\qquad
 B_0=S\begin{pmatrix}a&0\\0&b\end{pmatrix}S^{-1}
 =\begin{pmatrix}a&s(b-a)\\0&b\end{pmatrix}.
$$
For $c=(a+b)/2$ and $d=(a-b)/2$, the support function of $W(B_0)$ at $\theta$ is
$$
 \operatorname{Re}(e^{-i\theta}c)
 +\sqrt{\big(\operatorname{Re}(e^{-i\theta}d)\big)^2+s^2|b-a|^2/4}
 \ge -|c|+s|b-a|/2.
$$
Choose $s$ so that the last bound exceeds $R+1$, and choose $\eta>0$ such that $\|S\|\,\|S^{-1}\|\eta<1$.

By Corollary~\ref{cor:blocks}, choose orthogonal infinite projections $p_1,p_2$ with $p_1Ap_2=p_2Ap_1=0$ and $\|p_j(A-\lambda_jI)p_j\|<\eta$, where $(\lambda_1,\lambda_2)=(a,b)$. Set $p=p_1+p_2$. The projections $p_1,p_2$ are equivalent, so matrix units with diagonal projections $p_1,p_2$ identify $S$ and $B_0$ with elements of a scalar matrix algebra in $p{\R}p$. Under this identification $\|pAp-ap_1-bp_2\|<\eta$. With $L=S+I-p$, we have
$$
 L^{-1}=S^{-1}+I-p,\qquad
 pLAL^{-1}p=S(pAp)S^{-1},\qquad
 \|pLAL^{-1}p-B_0\|
 \le\|S\|\|S^{-1}\|\eta<1.
$$

Let $\pi_p:p{\R}p\to p{\R}p/(p{\J}p)$ be the quotient map. Since $p\sim I$ and $I\notin{\J}$, we have $p\notin{\J}$ and $\pi_p(p)\ne0$. The restriction of $\pi_p$ to the scalar matrix algebra is injective by simplicity of $M_2(\mathbb C)$. By spectral permanence and the support-function formula, the numerical range of $\pi_p(B_0)$ in the quotient corner is $W(B_0)$. For an element $x$ of this quotient, write $W_p(x)$ for its state numerical range. For every $\theta$,
$$
 h_{W_p(\pi_p(pLAL^{-1}p))}(\theta)
 \ge h_{W(B_0)}(\theta)
 -\|\pi_p(pLAL^{-1}p-B_0)\|>R.
$$
Thus $R\overline{\mathbb D}\subseteq W_p(\pi_p(pLAL^{-1}p))$. If $\omega$ is a state on $p{\R}p$ vanishing on $p{\J}p$, then $T\mapsto\omega(pTp)$ is a state on ${\R}$ vanishing on ${\J}$. This gives $W_p(\pi_p(pLAL^{-1}p))\subseteq W_e^{{\R}}(LAL^{-1})$.
\end{proof}

\begin{corollary}\label{cor:ultra}
Suppose ${\R}$ is a factor of type $\mathrm{II}_\infty$. Let $A\in{\R}$ with $\pi(A)\notin\mathbb C\pi(I)$. For every $X\in{\R}$ there is a unital trace-preserving linear map $\Psi:{\R}\to{\R}$ with $\Psi(A)=X$. The map is sequentially continuous in the norm, strong operator and weak operator topologies.
\end{corollary}

\begin{proof}
Choose a number $r>\|X\|$ and $L$ as in Lemma~\ref{lem:similarity}. Apply Theorem~\ref{thm:bistochastic} to $\frac{LAL^{-1}}{r}$ and $\frac{X}{r}$ to obtain a normal unital trace-preserving completely positive map $\Phi:{\R}\to{\R}$ with $\Phi(\frac{LAL^{-1}}{r})=\frac{X}{r}$. Hence $\Phi(LAL^{-1})=X$. Define $\Psi(T)=\Phi(LTL^{-1})$. For $T\in\mathcal T_\tau$, the ideal property gives $LTL^{-1}\in\mathcal T_\tau$ and $\tau(LTL^{-1})=\tau(TL^{-1}L)=\tau(T)$. Thus $\Psi$ is unital and trace preserving. Left and right multiplication by fixed operators are continuous in the three stated topologies, so $\Psi$ has the required sequential continuity.
\end{proof}

\begin{remark}\label{rem:ultra-scalar}
If $\pi(A)=\lambda\pi(I)$, every bounded unital trace-preserving linear map preserves ${\J}$ and hence sends $A$ into $\lambda I+{\J}$ and thus cannot reach every $X$. Theorem~\ref{thm:bistochastic} and Corollary~\ref{cor:ultra} give two extensions to factors of type $\mathrm{II}_\infty$ asked in \cite[Question~5.3]{BL2016}.
\end{remark}

\noindent\textbf{Funding.} This work is partially supported by the National Natural Science Foundation of China (12471124) and the Natural Science Foundation of Shandong Province, China (ZR2025MS93).\\

\noindent\textbf{Author contributions.} All authors performed the research and wrote the first draft of the manuscript. All authors read and approved the final manuscript.\\

\noindent\textbf{Data availability.} This article has no associated data.\\

\noindent\textbf{Competing interests.} The authors declare that they have no conflict of interest.\\

\noindent\textbf{Declaration of AI Assistance.} The authors used ChatGPT (OpenAI) to discuss and develop mathematical arguments and improve the writing. We carefully reviewed every suggestion given by AI and independently checked the mathematical content. Authors take full responsibility for the final manuscript.\\

\end{document}